\documentclass[12pt]{article}  
\usepackage{amsmath, amssymb, amsthm}
\usepackage{geometry}
\usepackage{graphicx}
\usepackage{hyperref}
\usepackage{algorithm}
\usepackage{algpseudocode}
\usepackage{booktabs}
\usepackage{array}
\usepackage{amsmath, amssymb, amsthm}
\newtheorem{theorem}{Theorem}[section]
\newtheorem{lemma}[theorem]{Lemma}
\newtheorem{corollary}[theorem]{Corollary}
\newtheorem{remark}[theorem]{Remark}
\newtheorem{definition}[theorem]{Definition}

\newtheorem*{problem}{Problem}

\title{On the (free) lattice crosspolytope problem in dimension 6}
\author{
Shaoang WANG$^{1}$, Yicheng XIANG$^{1}$, Yuqin ZHANG$^{*2}$\\[4pt]
$^{1}$Center for Applied Mathematics, Tianjin University,\\
Tianjin 300072, China\\[4pt]$^{2}$School of Mathematics, Tianjin University, Tianjin 300354, China\\
$^{*}$Corresponding author.\\
E-mail: yuqinzhang@tju.edu.cn; forerunner@tju.edu.cn;\\
xymaths@tju.edu.cn
}
\date{}

\begin{document}

\maketitle

\begin{abstract}
Let $\Lambda$ be an $n$-dimensional lattice in $\mathbb{R}^n$, and
let $v_1,\ldots,v_n\in\Lambda$ be linearly independent. The points
$\pm v_1,\ldots,\pm v_n$ determine the crosspolytope
\[
O=\operatorname{conv}\{\pm v_1,\ldots,\pm v_n\}.
\]
We study the classification of admissible lattices for which
$\operatorname{int}(O)\cap\Lambda=\{0\}$, as well as free admissible
lattices for which
\[
O\cap\Lambda=\{0,\pm v_1,\ldots,\pm v_n\}.
\]

We develop a finite recursive classification framework that reduces
the $n$-dimensional problem to the corresponding classification in
dimension $n-1$. The method separates the problem according to the
natural section
\[
\Lambda'=\Lambda\cap
\operatorname{span}_{\mathbb{R}}\{v_1,\ldots,v_{n-1}\},
\]
and gives explicit divisibility, vertex-inclusion, and finite
admissibility criteria for the resulting extensions.

As an application, we obtain a complete classification of the
five-dimensional free admissible lattices: up to the signed
permutation symmetries of the crosspolytope, there are exactly $85$
equivalence classes. Of these, $83$ admit a Case~1 representation,
while exactly two do not. For the ordinary problem in dimension~5,
we obtain $572$ Case~1 equivalence classes and correct a previously
reported example for $p=35$. In dimension~6, we completely enumerate
the Case~1 lattices and determine the exact existence thresholds
\[
p_6^*=194
\qquad\text{and}\qquad
p_6=210
\]
for the free and ordinary problems, respectively.
\end{abstract}



\section{Introduction}
Throughout this paper, $\mathbb{R}^{n}$ denotes the $n$-dimensional Euclidean space. For a set $M\subset\mathbb{R}^{n}$ we denote the convex hull and the interior of $M$ by conv($M$) and int($M$), respectively. The boundary of a set $K\subset\mathbb{R}^{n}$ is denoted by $\operatorname{bd}(K)$.

Let $\Lambda\subset\mathbb{R}^{n}$ be an $n$-dimensional lattice, and let $v_{1},v_{2},\ldots,v_{n}\in\Lambda$ be linearly independent. The crosspolytope
\[
O=\operatorname{conv}\{\pm v_{1},\ldots,\pm v_{n}\}=\left\{x\in\mathbb{R}^{n}:x=\sum_{i=1}^{n}\lambda_{i}v_{i},\ \sum_{i=1}^{n}|\lambda_{i}|\leq 1\right\}
\]
is called a \textit{lattice crosspolytope} if $\Lambda\cap\operatorname{int}(O)=\{0\}$. If, additionally, $\Lambda\cap\mathrm{bd}(O)=\{\pm v_{1},\ldots,\pm v_{n}\}$, then it is called a \textit{free lattice crosspolytope}. We define the following two classes of lattices:
\[\Lambda^{*}= \{\Lambda'\mid O\cap \Lambda'=\{0,\pm v_{1},\dots,\pm v_{n}\}\},\]
\[\Lambda^{**}= \{\Lambda' \mid int(O)\cap \Lambda'=\{0\},\pm v_{1},\dots,\pm v_{n}\in \Lambda' \}.\]
Clearly, $\Lambda^{*} \subseteq \Lambda^{**}.$ The lattice $\Lambda$ is called an \textit{admissible lattice} if $\Lambda \in \Lambda^{**}$. If, additionally, $\Lambda \in \Lambda^{*}$, then it is called a \textit{free admissible lattice}. The (free) lattice crosspolytope problem consists of determining the classes $\Lambda^{*}$ and $\Lambda^{**}$.

Let $p,a_{1},\ldots,a_{n}$ be integers satisfying $p>1$ and $\gcd(p,a_{1},\ldots,a_{n})=1$. For brevity, we use the notation $\{p;a_{1},\ldots,a_{n}\}$ for a vector represented in the form
\[
\frac{1}{p}(\pm a_{1}v_{1}\pm\cdots\pm a_{n}v_{n}),
\]
where the signs may be chosen independently. Since each $a_i$ may be replaced by an equivalent residue modulo $p$, and the signs can be absorbed into the choice of $\pm v_i$, we may assume without loss of generality that $|a_{i}|\leq p/2$ for $i=1,\ldots,n$.  We denote by $[u_{1},\ldots,u_{n}]$ the lattice generated by the basis $u_{1},\ldots,u_{n}$ . 

Two key parameters in this study are $p_{n}^{*}$ and $p_{n}$, defined as follows:
\begin{itemize}
    \item $p_{n}^{*}$: The smallest positive integer such that for every $p>p_{n}^{*}$, no lattice of the form 
    \[
    [v_{1},\ldots,v_{n-1},\{p;a_{1},\ldots,a_{n}\}]
    \]
    is a free admissible lattice.
    \item $p_{n}$: The smallest positive integer such that for every $p>p_{n}$, no lattice of the form    
    \[
    [v_{1},\ldots,v_{n-1},\{p;a_{1},\ldots,a_{n}\}]
    \] 
    is an admissible lattice.
\end{itemize}
These parameters provide natural existence thresholds for Case 1 in each dimension and, in particular, finite bounds for the corresponding computational searches.

The study of the free lattice crosspolytope problem dates back to 1904, when Minkowski \cite{minkowski1904}  introduced the lattice octahedron, namely a three-dimensional free lattice crosspolytope, in connection with the study of lattice packings. He classified all free admissible lattices in dimensions up to \(3\), thereby laying the foundation for subsequent work. Further historical details can be found in \cite{zong1996}.

The classification was subsequently extended to dimension 4 independently by Brunngraber \cite{brunngraber1944} and Wolff \cite{wolff1954}. Their proofs were technically involved and relied heavily on Minkowski's method of lattice adaptation. Mordell \cite{mordell1960} later gave a simpler proof for the case $n=4$, avoiding the more complicated method used by Minkowski. His approach was based instead on Diophantine inequalities and provided ideas that played an important role in subsequent work.

R. Bantegnie \cite{bantegnie1967}  was among the first researchers to use computer calculations in this problem. Using the BULL M40 computer at the University of Lille, he obtained partial results for the free lattice crosspolytope problem in dimension 5.

According to Wessels \cite{wessels1989}, a complete classification in dimension 5 had reportedly been obtained. However, to the best of our knowledge, no published account of this classification is available.

The corresponding lattice crosspolytope problem, in which additional lattice points on the boundary are allowed, has also been studied. The results for \(n = 2,3,4\) can be found in \cite{bantegnie1962, bantegnie1965, laub1946}. Bantegnie \cite{bantegnie1967} determined the values $p_5^{*}=41$ and $p_5=48$, but did not provide a complete classification of all corresponding lattices.

Table~\ref{tab:known} summarizes the values of \(p_n^*\) and \(p_n\) reported in the existing literature.

\begin{table}[ht]
\centering
\caption{Known values of \(p_n^*\) and \(p_n\) for \(n = 2,3,4,5\)}
\label{tab:known}
\begin{tabular}{lccccc}
\toprule
Dimension \(n\) & 2 & 3 & 4 & 5 \\
\midrule
\(p_n^*\) & 1 & 2 & 5 & 41 \\
\(p_n\) & 2 & 4 & 16 & 48 \\
\bottomrule
\end{tabular}
\end{table}

Prior to the present work, the exact values of these parameters for \(n = 6\) were unknown, making dimension 6 the natural next case to consider.

\section{Theoretical Foundations}
We begin with the simplest situation, which we call \textbf{Case 1}. In this case, the \(n\)-dimensional lattice \(\Lambda\) contains the \((n-1)\)-dimensional sublattice \([v_1, \ldots, v_{n-1}]\). This case forms the basis of our recursive approach.

In the theoretical discussion below, we may first restrict attention to the case \(a_i\not\equiv0\pmod p\) for every \(i\). Indeed, if \(a_i\equiv0\pmod p\) for some \(i\), the corresponding coefficient disappears modulo \(p\), and the problem reduces to a lower-dimensional case, which can be treated separately.

The following lemma, based on the work of Mordell \cite{mordell1960}, gives a fundamental arithmetic criterion for determining whether \(O\) is a (free) lattice crosspolytope.

\begin{lemma}\label{lemma:mordell_criterion}
Let \(\Lambda = [v_1, \ldots, v_{n-1}, \{p; a_1, \ldots, a_n\}]\) be an \(n\)-dimensional lattice. Then:
\begin{enumerate}
    \item \(O\) is an \(n\)-dimensional free lattice crosspolytope if and only if for all integer tuples \((x_1,\ldots,x_{n-1},x)\) other than those representing \(0\) or one of the vertices \(\pm v_1,\ldots,\pm v_n\), we have
    \[
    \sum_{i=1}^{n-1}\Bigl|\frac{a_i x}{p} - x_i\Bigr| + \Bigl|\frac{a_n x}{p}\Bigr| > 1. \tag{2.1}
    \]
    
    \item \(O\) is an \(n\)-dimensional lattice crosspolytope if and only if for all integers \(x_1,\ldots,x_{n-1},x\) not all zero, we have
    \[
    \sum_{i=1}^{n-1}\Bigl|\frac{a_i x}{p} - x_i\Bigr| + \Bigl|\frac{a_n x}{p}\Bigr| \geq 1. \tag{2.2}
    \]
\end{enumerate}
\end{lemma}

\begin{proof}
We first prove part (1). Assume without loss of generality that $a_{n}>0$ (the sign can be absorbed into the choice of $\pm$ in the notation).

For every $ y\in \Lambda \backslash \{0,\pm v_{1},\ldots,\pm v_{n}\}$, there exists integers $x_{1},\ldots,x_{n-1},x$ such that
\[y=-\sum_{i=1}^{n-1}x_{i}v_{i}+\frac{x}{p}(a_{1}v_{1}+\ldots+a_{n}v_{n})=\sum_{i=1}^{n-1}(\frac{a_{i}x}{p}-x_{i})v_{i}+(\frac{a_{n}x}{p})v_{n}.\]
Since \(O\) is a free lattice crosspolytope, every lattice point
\[
y\in\Lambda\setminus\{0,\pm v_1,\ldots,\pm v_n\}
\]
lies outside \(O\). By the description of $O$ in terms of the basis $v_1,\cdots, v_n$, this is equivalent to (2.1).

Conversely, if (2.1) holds for every integer tuple not representing the origin or a vertex, then every other lattice point lies outside \(O\). Hence
\[
O\cap\Lambda=\{0,\pm v_1,\ldots,\pm v_n\},
\]
and \(O\) is a free lattice crosspolytope.

The proof of part (2) is analogous. In this case, \(O\) is a lattice crosspolytope if and only if every nonzero lattice point lies outside \(\operatorname{int}(O)\). Hence boundary points are allowed, and the strict inequality in (2.1) is replaced by the non-strict inequality in (2.2).
\end{proof}
This lemma turns the geometric conditions into arithmetic ones. Instead of directly searching for lattice points in the crosspolytope, we may check the corresponding Diophantine inequalities.

The next theorem simplifies the search space. It shows that in Case 1, the last coefficient \(a_n\) must be \(\pm 1\).

\begin{theorem} \label{thm:coeff_reduction}
Let $\Lambda=[v_{1},\ldots,v_{n-1},\{p;a_{1},\ldots,a_{n}\}]$ be an $n$-dimensional lattice such that $O$ is an $n$-dimensional (free) lattice crosspolytope. Then $|a_{n}|=1$.
\end{theorem}

\begin{proof}
Without loss of generality, assume that \(a_n>0\), since the sign can be absorbed into the choice of \(\pm\) in the notation. Since \(O\) is a (free) lattice crosspolytope, \(v_n\in\Lambda\). Moreover,
\[
\left\{v_1,\ldots,v_{n-1}, \frac1p(a_1v_1+\cdots+a_nv_n)\right\}
\]
is a basis of \(\Lambda\). Hence, there exist integers \(b_1,\ldots,b_n\) such that
\[
v_n=\sum_{i=1}^{n-1}b_iv_i+\frac{b_n}{p}(a_1v_1+\cdots+a_nv_n).
\]
Collecting the coefficients of \(v_1,\ldots,v_n\), we obtain
\[
v_n= \sum_{i=1}^{n-1}\left(b_i+\frac{b_na_i}{p}\right)v_i +\frac{b_na_n}{p}v_n.
\]
Since \(v_1,\ldots,v_n\) are linearly independent, comparison of coefficients yields
\[
b_i+\frac{b_na_i}{p}=0 \quad(i=1,\ldots,n-1), \qquad \frac{b_na_n}{p}=1.
\]
Thus
\[
b_na_n=p.
\]
Hence \(a_n\mid p\) and
\[
b_n=\frac{p}{a_n}.
\]
Substituting this into the first set of equalities gives
\[
b_i+\frac{a_i}{a_n}=0 \quad(i=1,\ldots,n-1).
\]
Since \(b_i\in\mathbb Z\), it follows that \(a_n\mid a_i\) for every \(i=1,\ldots,n-1\). Together with \(a_n\mid p\), this implies that \(|a_n|\) divides \(\gcd(p,a_1,\ldots,a_n)\). By the defining assumption
\[
\gcd(p,a_1,\ldots,a_n)=1,
\]
we conclude that \(|a_n|=1\). This completes the proof.
\end{proof}
This theorem significantly reduces the search space: in Case 1, we may assume \(a_n=1\). Thus, instead of searching over all $a_{n}$ with $|a_{n}|\leq p/2$, we only need to consider \(a_n=1\).

To implement an algorithm based on Lemma 2.1, we need to transform the condition into a form suitable for computation. Starting from (2.1) and multiplying by $p$, we obtain the equivalent condition:
\[
\sum_{i=1}^{n-1}|a_{i}x-px_{i}|+|a_{n}x|>p. \tag{2.1\('\)}
\]
We can make several observations that simplify the verification of this condition:
\begin{enumerate}
    \item If \(|a_ix-px_i|=p\) for some \(i\), or if \(|a_nx|=p\), then the left-hand side of (2.1\('\)) is at least \(p\). If any of the remaining terms is nonzero, then (2.1\('\)) holds automatically. Otherwise, the corresponding point has exactly one nonzero coordinate of absolute value \(1\) and hence is one of the vertices \(\pm v_1,\ldots,\pm v_n\). Therefore, when checking for non-vertex lattice points that may violate (2.1\('\)), it suffices to consider
\[
|a_i x - p x_i| < p \quad (i=1,\ldots,n-1), \qquad |a_n x| < p.
\]
    \item Since \(a_ix-px_i\equiv a_ix \pmod p\), minimizing over \(x_i\in\mathbb Z\) gives
\[
\min_{x_i\in\mathbb Z}|a_ix-px_i| = \min\{r_i, p-r_i\},
\]
where \(r_i\) is the least nonnegative residue of \(a_ix\) modulo \(p\).
    \item By Theorem 2.2, we have \(|a_n|=1\). Since the sign can be absorbed into the notation, we may assume that \(a_n=1\). Moreover, each \(a_i\) may be replaced by its representative of smallest absolute value modulo \(p\), so that
\[
1\le a_i\le\left\lfloor\frac{p}{2}\right\rfloor \qquad(i=1,\ldots,n-1).
\]
Finally, replacing a lattice point by its negative does not affect its membership in \(O\). Thus, for each nonzero residue class of \(x\) modulo \(p\), we may choose a representative of smallest absolute value. Hence it suffices to consider
\[
1\le x\le\left\lfloor\frac{p}{2}\right\rfloor.
\]
\end{enumerate}
Putting these observations together, we obtain a finite criterion suitable for computation. 
Therefore, the free lattice crosspolytope condition is equivalent to
\[
\sum_{i=1}^{n-1} \min\{a_i x \bmod p,\, p-(a_i x \bmod p)\} + x > p \tag{2.3}
\]
for every
\[
x=1,2,\ldots,\left\lfloor\frac{p}{2}\right\rfloor.
\]
Similarly, for the lattice crosspolytope problem, where additional lattice points on the boundary are allowed, the corresponding condition becomes
\[
\sum_{i=1}^{n-1} \min\{a_i x \bmod p,\, p-(a_i x \bmod p)\} + x \geq p \tag{2.3\('\)}
\]
for every
\[
x=1,2,\ldots,\left\lfloor\frac{p}{2}\right\rfloor.
\]
Thus, for each candidate tuple
\[
(p;a_1,\ldots,a_{n-1},1),
\]
the admissibility condition can be verified by checking only finitely many values of \(x\), namely
\[
x=1,\ldots,\left\lfloor\frac{p}{2}\right\rfloor.
\]
This finite criterion provides the basis for the computational search developed in the subsequent sections.

To make the computational search finite, we need an upper bound for $p$. Mordell \cite{mordell1960} and Bantegnie \cite{bantegnie1967} established the following classical bound:
\begin{lemma} \label{lemma:mordell_bound}
The parameters $p_{n}^{*}$ and $p_{n}$ satisfy
\[
p_{n}^{*}\leq p_{n}\leq n!,
\]
 Moreover, for $n\geq3$, 
 \[ 
 p_{n}<n!.
 \]
\end{lemma}
However, the factorial bound grows rapidly and is generally not sharp. A further upper bound can be obtained from Blichfeldt's theorem
\cite{blichfeldt1936}.
\begin{lemma} \label{lemma:blichfeldt}
Let there be given \(n\) pairs of lattice points
\[
\pm P_1,\ldots,\pm P_n
\]
in \(n\) independent directions from the origin, where
\[
P_j=(x_1^j,\ldots,x_n^j).
\]
Suppose that the smallest origin-symmetric convex surface containing these points contains no other lattice points in its interior. Then the absolute value of
\[
N=\det(P_1,\ldots,P_n)
\]
satisfies
\[
|N|<\left\lfloor\frac{4(n+1)(n+2)}{3\pi(n+3)}\right\rfloor^{n/2}\cdot\frac{(n+1)(n+2)}{(n+3)}\cdot\Gamma\left(1+\frac{n}{2}\right)=:B(n).
\]
\end{lemma}

\begin{theorem} \label{thm:improved_bound}
We have the improved upper bound
\[
p_{n}^{*}\leq p_{n}<\min\{n!,B(n)\}.
\]
\end{theorem}
\begin{proof}
By Lemma 2.3, we already have \(p_n<n!\). It therefore remains to prove that \(p_n<B(n)\).
Consider any admissible lattice of the form
\[
\Lambda=[v_1,\ldots,v_{n-1},\{p;a_1,\ldots,a_n\}]
\]
with determinant \(d>0\). Let
\[
\lambda=d^{-1/n}
\]
be the scaling factor, and define
\[
v_i'=\lambda v_i,\qquad i=1,\ldots,n,
\]
\[
v'=\lambda\{p;a_1,\ldots,a_n\}
=\frac{1}{p}(a_1v_1'+\cdots+a_nv_n').
\qquad
O'=\lambda O.
\]
Then the scaled lattice
\[
\Lambda'=[v_1',\ldots,v_{n-1}',v']
\]
has determinant \(1\). The scaling preserves the interior and boundary relations between lattice points and the crosspolytope, while leaving the parameter \(p\) unchanged.
Since
\[
v'=\frac{1}{p}(a_1v_1'+\cdots+a_nv_n'),
\]
the transformation matrix from the basis
\[
(v_1',\ldots,v_n')
\]
to
\[
(v_1',\ldots,v_{n-1}',v')
\]
has determinant \(a_n/p\). By Theorem 2.2, \(|a_n|=1\), and hence
\[
\left|\det(v_1',\ldots,v_n')\right|=p.
\]
Indeed,
\[
1=\det(\Lambda')
=\frac{|\det(v_1',\ldots,v_n')|}{p},
\]
so
\[
|\det(v_1',\ldots,v_n')|=p.
\]
The points
\[
\pm v_1',\ldots,\pm v_n'
\]
lie on the boundary of \(O'\), and by construction, the interior of \(O'\) contains no nonzero lattice points of \(\Lambda'\). Applying Lemma 2.4 to these points gives
\[
|\det(v_1',\ldots,v_n')|<B(n).
\]
Therefore, every admissible lattice of the above form satisfies \(p<B(n)\), and hence \(p_n<B(n)\).
Combining this with \(p_n<n!\), we obtain
\[
p_n<\min\{n!,B(n)\}.
\]
Finally, since \(p_n^*\leq p_n\), the theorem follows.
\end{proof}
\begin{remark}
  For large \(n\), \(B(n)\) is asymptotic to
\[
n!\cdot
\left(\frac{2e}{3\pi}\right)^{n/2}
\cdot\frac{n}{\sqrt{2}}.
\]
Although the improvement over the factorial bound may appear modest, Cusick and Wolfskill \cite{cusick1988} proved that
\[
p_n^*\geq\frac{n!}{2^n},
\]
which has a comparable asymptotic form to Blichfeldt's upper bound.
\end{remark}
So far, we have considered only Case~1, in which the lattice contains the
$(n-1)$-dimensional sublattice
\[
[v_1,\ldots,v_{n-1}].
\]
For the remaining cases, we first describe how the lower-dimensional
lattices arise.

Let $O$ be an $n$-dimensional (free) lattice crosspolytope with respect
to $\Lambda$, and set
\[
H=\operatorname{span}_{\mathbb R}\{v_1,\ldots,v_{n-1}\}.
\]
Then
\[
\Lambda'=\Lambda\cap H
\]
is an $(n-1)$-dimensional (free) admissible lattice associated with the
crosspolytope
\[
O'=O\cap H
   =\operatorname{conv}\{\pm v_1,\ldots,\pm v_{n-1}\}.
\]
In particular,
\[
[v_1,\ldots,v_{n-1}]\subseteq\Lambda'.
\]

Indeed, the vertices $\pm v_1,\ldots,\pm v_{n-1}$ belong to $\Lambda'$.
In the free case, any lattice point of $O'\cap\Lambda'$ other than the
origin and the vertices would also belong to $O\cap\Lambda$, contradicting
the free admissibility of $\Lambda$. In the lattice crosspolytope case,
the relative interior of $O'$ in $H$ is contained in
$\operatorname{int}(O)$. Hence any nonzero lattice point in
$\operatorname{relint}_H(O')$ would also be a nonzero lattice point in
$\operatorname{int}(O)\cap\Lambda$, contradicting the admissibility of
$\Lambda$. Thus, in either case, the corresponding admissibility
condition is inherited by $\Lambda'$.

Let
\[
L_0=[v_1,\ldots,v_{n-1}]
\]
and set
\[
d=[\Lambda':L_0].
\]
If $d=1$, then $\Lambda'=L_0$, which corresponds to Case~1 considered
above. We therefore turn to the remaining cases, for which $d>1$.

To analyze such extensions, suppose that
\[
\Lambda=[\Lambda',v],
\]
where
\[
v=\frac{1}{p}
(a_1v_1+\cdots+a_{n-1}v_{n-1}+a_nv_n),
\qquad
\gcd(p,a_1,\ldots,a_n)=1.
\]
Unlike in Case~1, we cannot in general assume that $|a_n|=1$, since
the lattice $[L_0,v]$ need not contain $v_n$, even though the larger
lattice $[\Lambda',v]$ does.
\begin{lemma}
Let
\[
L_0=[v_1,\ldots,v_{n-1}]\subseteq\Lambda',
\qquad
d=[\Lambda':L_0],
\]
and suppose that
\[
\Lambda=[\Lambda',v]
\]
is an $n$-dimensional (free) admissible lattice, where
\[
v=\frac{1}{p}(a_1v_1+\cdots+a_nv_n),
\qquad
\gcd(p,a_1,\ldots,a_n)=1.
\]
Then
\[
|a_n|\mid p
\qquad\text{and}\qquad
|a_n|\mid d.
\]
In particular,
\[
|a_n|\mid\gcd(p,d).
\]
\end{lemma}

\begin{proof}
Since $v_n\in\Lambda=[\Lambda',v]$, there exist
$u\in\Lambda'$ and $b\in\mathbb Z$ such that
\[
v_n=u+bv.
\]
Since
\[
\Lambda'\subseteq
\operatorname{span}_{\mathbb R}\{v_1,\ldots,v_{n-1}\},
\]
comparison of the coefficients of $v_n$ gives
\[
\frac{ba_n}{p}=1.
\]
Hence
\[
ba_n=p,
\]
and therefore
\[
|a_n|\mid p.
\]
Moreover,
\[
u
=
-\frac{1}{a_n}
(a_1v_1+\cdots+a_{n-1}v_{n-1})
\in\Lambda'.
\]
Thus
\[
a_nu\in L_0.
\]

We claim that the order of $u+L_0$ in the finite group
$\Lambda'/L_0$ is $|a_n|$. Suppose that $ku\in L_0$ for some
positive integer $k$. Since $v_1,\ldots,v_{n-1}$ form a basis of
$L_0$, we obtain
\[
a_n\mid ka_i,
\qquad i=1,\ldots,n-1.
\]
Since $|a_n|\mid p$ and
\[
\gcd(p,a_1,\ldots,a_n)=1,
\]
we have
\[
\gcd(a_n,a_1,\ldots,a_{n-1})=1.
\]
Hence, by Bezout's identity, there exist integers
$r,s_1,\ldots,s_{n-1}$ such that
\[
ra_n+\sum_{i=1}^{n-1}s_i a_i=1.
\]
Multiplying by $k$ and using $a_n\mid ka_i$ for every $i<n$,
we obtain
\[
a_n\mid k.
\]
Therefore the order of $u+L_0$ is exactly $|a_n|$.

Since the order of an element of the finite group $\Lambda'/L_0$
divides the order of the group,
\[
|a_n|
\mid
|\Lambda'/L_0|
=
[\Lambda':L_0]
=
d.
\]
Together with $|a_n|\mid p$, this gives
\[
|a_n|\mid\gcd(p,d).
\]
\end{proof}

Consequently, for a fixed \((n-1)\)-dimensional lattice \(\Lambda'\), the possible values of \(|a_n|\) are restricted to the positive divisors of \(d=[\Lambda':L_0]\). More precisely, for each \(p\), it suffices to consider
\[
|a_n|\mid\gcd(p,d).
\]
\begin{corollary}
Under the assumptions of Lemma~2.7,
\[
\frac{pd}{|a_n|}<B(n).
\]
In particular,
\[
p<B(n).
\]
\end{corollary}

\begin{proof}
Let
\[
L=[v_1,\ldots,v_n].
\]
Since
\[
[\Lambda':L_0]=d,
\qquad
L_0=[v_1,\ldots,v_{n-1}],
\]
the $(n-1)$-dimensional covolume of $\Lambda'$ in
$H=\operatorname{span}_{\mathbb R}\{v_1,\ldots,v_{n-1}\}$
is $1/d$ times that of $L_0$. Moreover, the component of
\[
v=\frac{1}{p}(a_1v_1+\cdots+a_nv_n)
\]
transverse to $H$ is $a_n/p$ times that of $v_n$. Therefore,
\[
\det(\Lambda)
=
\frac{|a_n|}{pd}\det(L),
\]
and hence
\[
[\Lambda:L]
=
\frac{\det(L)}{\det(\Lambda)}
=
\frac{pd}{|a_n|}.
\]

Scale $\Lambda$ so that its determinant is $1$. Under this scaling,
the determinant of the lattice generated by the vertices becomes
\[
\frac{pd}{|a_n|}.
\]
Since admissibility is preserved under scaling, Lemma~2.4 gives
\[
\frac{pd}{|a_n|}<B(n).
\]
By Lemma~2.7, $|a_n|\mid d$, and hence $|a_n|\le d$. Therefore,
\[
p\le\frac{pd}{|a_n|}<B(n),
\]
so
\[
p<B(n).
\]
\end{proof}
Consequently, for each known $(n-1)$-dimensional (free) admissible
lattice $\Lambda'$, only finitely many extension vectors need to be
considered. Indeed, if
\[
d=[\Lambda':L_0],
\]
then Lemma~2.7 and Corollary~2.8 imply
\[
a_n\mid\gcd(p,d),\qquad a_n>0,\qquad p<B(n).
\]
Moreover, for $i=1,\ldots,n-1$, replacing $a_i$ by $a_i+kp$,
where $k\in\mathbb Z$, replaces $v$ by $v+kv_i$. Since
\[
v_i\in L_0\subseteq\Lambda',
\]
this does not change the lattice $[\Lambda',v]$. Hence we may choose
\[
0\le a_i<p,\qquad i=1,\ldots,n-1.
\]
Together with the primitive condition
\[
\gcd(p,a_1,\ldots,a_n)=1,
\]
these restrictions give a finite set of preliminary candidate
extension vectors
\[
v=\frac{1}{p}(a_1v_1+\cdots+a_nv_n).
\]
The candidates must subsequently be checked for containment of all
the vertices of $O$ and for the corresponding admissibility condition.
\begin{theorem}
Let
\[
O=\operatorname{conv}\{\pm v_1,\ldots,\pm v_n\}
\]
be an $n$-dimensional (free) lattice crosspolytope with respect to a
lattice $\Lambda$, and let
\[
H=\operatorname{span}_{\mathbb R}\{v_1,\ldots,v_{n-1}\},
\qquad
\Lambda'=\Lambda\cap H.
\]
Set
\[
L_0=[v_1,\ldots,v_{n-1}],
\qquad
d=[\Lambda':L_0].
\]
Then there exists an extension vector
\[
v=\frac{1}{p}(a_1v_1+\cdots+a_nv_n)
\]
such that
\[
\Lambda=[\Lambda',v],
\]
where
\[
1\le p<B(n),\qquad
a_n\mid\gcd(p,d),\qquad
a_n>0,
\]
\[
0\le a_i<p,\qquad i=1,\ldots,n-1,
\]
and
\[
\gcd(p,a_1,\ldots,a_n)=1.
\]
Consequently, every $n$-dimensional (free) admissible lattice occurs
among the extensions of an $(n-1)$-dimensional (free) admissible lattice
by one of the finitely many candidate vectors satisfying these
conditions.
\end{theorem}

\begin{proof}
As shown above,
\[
\Lambda'=\Lambda\cap H
\]
is an $(n-1)$-dimensional (free) admissible lattice containing
\[
L_0=[v_1,\ldots,v_{n-1}].
\]

We first show that $\Lambda/\Lambda'$ is torsion-free. Suppose that
$x\in\Lambda$ and that $kx\in\Lambda'$ for some nonzero integer $k$.
Since $\Lambda'\subseteq H$, we have $kx\in H$. As $H$ is a real
linear subspace, it follows that $x\in H$. Hence
\[
x\in\Lambda\cap H=\Lambda',
\]
so $x+\Lambda'$ is the zero element of $\Lambda/\Lambda'$.
Therefore $\Lambda/\Lambda'$ is torsion-free.

Moreover,
\[
\operatorname{rank}(\Lambda/\Lambda')
=
\operatorname{rank}(\Lambda)-\operatorname{rank}(\Lambda')
=1.
\]
Since $\Lambda/\Lambda'$ is a finitely generated torsion-free abelian
group of rank one,
\[
\Lambda/\Lambda'\cong\mathbb Z.
\]
Hence there exists $v\in\Lambda$ whose coset generates
$\Lambda/\Lambda'$, and therefore
\[
\Lambda=[\Lambda',v].
\]

Let
\[
L=[v_1,\ldots,v_n].
\]
Since $L$ is a full-rank sublattice of $\Lambda$, the quotient
$\Lambda/L$ is finite. Hence
\[
v\in L\otimes_{\mathbb Z}\mathbb Q,
\]
and we may write
\[
v=\frac{1}{p}(a_1v_1+\cdots+a_nv_n),
\qquad p>0,
\]
with
\[
\gcd(p,a_1,\ldots,a_n)=1.
\]

By Lemma~2.7,
\[
|a_n|\mid\gcd(p,d).
\]
Replacing $v$ by $-v$, if necessary, does not change
$[\Lambda',v]$. Thus we may assume $a_n>0$, and hence
\[
a_n\mid\gcd(p,d).
\]
By Corollary~2.8,
\[
p<B(n).
\]

For each $i=1,\ldots,n-1$, replacing $a_i$ by $a_i+kp$,
$k\in\mathbb Z$, replaces $v$ by $v+kv_i$. Since
\[
v_i\in L_0\subseteq\Lambda',
\]
this does not change $[\Lambda',v]$. Therefore we may choose
\[
0\le a_i<p,\qquad i=1,\ldots,n-1.
\]

Thus every $n$-dimensional (free) admissible lattice arises from an
$(n-1)$-dimensional (free) admissible lattice and an extension vector
satisfying the stated conditions. Since $p<B(n)$,
$a_n\mid\gcd(p,d)$, and each $a_i$, $i<n$, ranges over a complete
set of residues modulo $p$, only finitely many such candidate vectors
need to be considered.
\end{proof}
To determine which of these candidate extensions are (free) admissible,
fix an $(n-1)$-dimensional (free) admissible lattice $\Lambda'$ and
write it in the triangular form
\[
\Lambda'=[v'_1,\ldots,v'_{n-1}],
\]
where
\[
v'_j=\frac{1}{p_j}
\left(
a_{1,j}v_1+\cdots+a_{j,j}v_j
\right),
\qquad j=1,\ldots,n-1,
\]
with the corresponding triangular coefficients as above.

Let
\[
\Lambda=[\Lambda',v],
\qquad
v=\frac{1}{p}(a_1v_1+\cdots+a_nv_n).
\]
Every lattice point of $\Lambda$ can be written as
\[
w=xv-\sum_{j=1}^{n-1}x_jv'_j,
\qquad
x,x_1,\ldots,x_{n-1}\in\mathbb Z.
\]
Hence
\[
w=
\sum_{i=1}^{n-1}
\left(
\frac{a_i}{p}x-
\sum_{j=i}^{n-1}\frac{a_{i,j}}{p_j}x_j
\right)v_i
+
\frac{a_n}{p}xv_n.
\]
Since
\[
O=\operatorname{conv}\{\pm v_1,\ldots,\pm v_n\},
\]
the condition $w\in O$ is equivalent to
\[
\sum_{i=1}^{n-1}
\left|
\frac{a_i}{p}x-
\sum_{j=i}^{n-1}\frac{a_{i,j}}{p_j}x_j
\right|
+
\frac{|a_n|}{p}|x|
\le1.
\tag{2.5}
\]

In the free case, the candidate extension is admissible if every
solution of (2.5) corresponds to either the origin or one of the
vertices $\pm v_1,\ldots,\pm v_n$. In the lattice crosspolytope case,
it is sufficient to exclude every nonzero lattice point for which the
left-hand side of (2.5) is strictly less than $1$.

When $x=0$, the corresponding lattice point belongs to $\Lambda'$,
and hence it is already controlled by the (free) admissibility of the
lower-dimensional lattice $\Lambda'$. It therefore remains to consider
$x\ne0$; a finite range for $x$ will be derived below.

We now bound the search ranges of the integer variables in~(2.5).
If a lattice point satisfying~(2.5) has $x=0$, then it belongs to
$\Lambda'$, and is therefore already controlled by the (free)
admissibility of the lower-dimensional lattice $\Lambda'$.
Hence it remains to consider $x\ne0$.

Moreover, the last term in~(2.5) implies
\[
|a_nx|\le p.
\]
If $|a_nx|=p$, then the last term in~(2.5) is equal to $1$.
Consequently, all the remaining terms must vanish, and the
corresponding lattice point is one of the vertices $\pm v_n$.
Thus, in searching for additional lattice points, it suffices to
consider
\[
0<|a_nx|<p.
\tag{2.6}
\]
Since $a_n>0$ and $a_n\mid p$, this is equivalent to
\[
1\le |x|\le \frac{p}{a_n}-1.
\]
By central symmetry, it is enough in the actual search to take
\[
1\le x\le \frac{p}{a_n}-1.
\]

We next bound $x_{n-1}$. From the $(n-1)$-st term of~(2.5), we have
\[
\left|
\frac{a_{n-1}}{p}x
-
\frac{a_{n-1,n-1}}{p_{n-1}}x_{n-1}
\right|
\le 1.
\]
Hence, by the triangle inequality,
\[
\frac{|a_{n-1,n-1}|}{p_{n-1}}|x_{n-1}|
\le
1+\frac{|a_{n-1}|}{p}|x|.
\]
By~(2.6),
\[
\frac{|x|}{p}<\frac{1}{|a_n|},
\]
and therefore
\[
|x_{n-1}|
<
\frac{p_{n-1}}{|a_{n-1,n-1}|}
\left(
1+\frac{|a_{n-1}|}{|a_n|}
\right).
\]
Thus $x_{n-1}$ ranges over only finitely many integers.

Proceeding recursively, suppose that finite bounds have already been
obtained for $x_{i+1},\ldots,x_{n-1}$. From the $i$-th term of~(2.5),
we have
\[
\left|
\frac{a_i}{p}x
-
\frac{a_{i,i}}{p_i}x_i
-
\sum_{j=i+1}^{n-1}\frac{a_{i,j}}{p_j}x_j
\right|
\le 1.
\]
Hence,
\[
\frac{|a_{i,i}|}{p_i}|x_i|
\le
1+\frac{|a_i|}{p}|x|
+
\sum_{j=i+1}^{n-1}
\frac{|a_{i,j}|}{p_j}|x_j|,
\]
and therefore
\[
|x_i|
\le
\frac{p_i}{|a_{i,i}|}
\left(
1+\frac{|a_i|}{p}|x|
+
\sum_{j=i+1}^{n-1}
\frac{|a_{i,j}|}{p_j}|x_j|
\right).
\tag{2.7}
\]
Since $a_{i,i}\ne0$, and since $x,x_{i+1},\ldots,x_{n-1}$
already range over finite sets, the right-hand side is bounded.
Taking its maximum over these finitely many possibilities gives a
finite positive integer $b_i$ such that
\[
|x_i|\le b_i.
\]

Applying this argument successively for
\[
i=n-1,n-2,\ldots,1,
\]
we obtain positive integers $b_1,\ldots,b_{n-1}$ such that
\[
|x_i|\le b_i,
\qquad i=1,\ldots,n-1.
\]
Consequently, it suffices to test the finitely many integer tuples
satisfying
\[
|x_i|\le b_i,
\qquad i=1,\ldots,n-1,
\]
together with
\[
0<|a_nx|<p.
\]
Thus the admissibility of every candidate extension can be determined
by a finite computation.

This analysis completes the proof of our main algorithmic theorem:
\begin{theorem}
Suppose that complete classifications of all \((n-1)\)-dimensional free admissible lattices and all \((n-1)\)-dimensional admissible lattices associated with the given lattice crosspolytope are available. Then there exists a finite algorithm that determines all \(n\)-dimensional free admissible lattices and all \(n\)-dimensional admissible lattices.

More precisely, let
\[
L_0=[v_1,\ldots,v_{n-1}],
\]
and let
\[
\Lambda'
\]
run through the known \((n-1)\)-dimensional free admissible lattices or admissible lattices, respectively, containing \(L_0\). For each such \(\Lambda'\), set
\[
d=[\Lambda':L_0].
\]
The algorithm consists of the following two cases.

\begin{enumerate}
\item \textbf{Case 1: \(d=1\).}
In this case,
\[
\Lambda'=L_0.
\]
By Theorem~2.2, $|a_n|=1$; replacing $v$ by $-v$ if necessary,
we may take $a_n=1$. Thus we enumerate the vectors
\[
v= \frac1p (a_1v_1+\cdots+a_{n-1}v_{n-1}+v_n)
\]
satisfying condition (2.3) in the free case and condition (2.3\('\)) in the lattice crosspolytope case. By Theorem 2.5, only finitely many values of \(p\) need to be considered.

\item \textbf{Remaining cases: \(d>1\).}
For each \((n-1)\)-dimensional lattice \(\Lambda'\), enumerate the candidate extension vectors
\[
v= \frac1p (a_1v_1+\cdots+a_{n-1}v_{n-1}+a_nv_n)
\]
satisfying
\[
1\le p<B(n),
\]
\[
a_n\mid\gcd(p,d),\qquad a_n>0,
\]
and
\[
0\le a_i<p, \qquad i=1,\ldots,n-1,
\]
subject to the defining primitive condition on
\[
(p;a_1,\ldots,a_n).
\]
For each such vector, first verify that
\[
v_n\in[\Lambda',v].
\]
Candidates that fail this condition are discarded. For every remaining candidate, free admissibility is determined by
testing~(2.5) and excluding every solution corresponding to a lattice
point other than the origin and the vertices. In the lattice
crosspolytope case, the strict version of~(2.5) is used to exclude
nonzero interior lattice points.
\end{enumerate}

The search in both cases is finite. In Case 1 this follows from Theorem 2.5 and the finite criterion (2.3) or (2.3\('\)). In the remaining cases, Corollary 2.8 gives the bound \(p<B(n)\), Lemma 2.7 restricts \(a_n\) to the divisors of \(\gcd(p,d)\), and the discussion following (2.5) gives finite bounds for all the integer variables occurring in the admissibility test.

Conversely, every \(n\)-dimensional (free) admissible lattice occurs in this enumeration. Indeed, for any such lattice \(\Lambda\), let
\[
H=\operatorname{span}_{\mathbb R}\{v_1,\ldots,v_{n-1}\}
\]
and
\[
\Lambda'=\Lambda\cap H.
\]
Then \(\Lambda'\) is an \((n-1)\)-dimensional (free) admissible lattice and therefore occurs in the assumed lower-dimensional classification. By Theorem 2.9, \(\Lambda\) can be written in the form
\[
\Lambda=[\Lambda',v]
\]
for one of the candidate extension vectors listed above. Hence no \(n\)-dimensional (free) admissible lattice is omitted.

Therefore, the above procedure gives a complete finite recursive algorithm for the \(n\)-dimensional (free) lattice crosspolytope problem.
\end{theorem}
Theorem 2.10 establishes the theoretical basis for a finite recursive classification algorithm. The enumeration described above, however, may contain different parameter tuples representing equivalent lattice configurations. This redundancy already occurs in Case 1, where the standard lower-dimensional lattice
\[
[v_1,\ldots,v_{n-1}]
\]
admits the natural symmetries induced by changes of representatives, sign changes, and permutations of the vertex vectors. Before carrying out the recursive computation, it is therefore useful to remove these redundant Case 1 representations and retain a canonical representative from each equivalence class.

In the next section, we introduce an essential classification procedure for this purpose. The resulting Case 1 classification will subsequently be used as part of the recursive computation in higher dimensions.

\section{Essential Classification}
A direct enumeration of Case 1 using condition (2.3) may produce more parameter tuples than those listed in the classical tabulations. This discrepancy does not indicate an error in the enumeration; rather, different parameter tuples may represent the same geometric lattice under the natural symmetries of the problem.

Consider a concrete example in dimension \(5\) with \(p=5\). A direct enumeration based on condition~(2.3) produces the following four candidate vectors:
\[
\{5;1,1,1,2,1\},\quad
\{5;1,1,2,2,1\},\quad
\{5;1,2,2,2,1\},\quad
\{5;2,2,2,2,1\}.
\]
However, Bantegnie's table~[3, Table I] contains only the following two representatives:
\[
\{5;1,1,1,2,1\},\quad
\{5;2,2,1,1,1\}.
\]
The additional vectors produced by our enumeration are not new lattices; they are equivalent to the representatives in Bantegnie's table under the natural symmetries of the problem. For instance,
\[
2\cdot\frac{1}{5}(v_{1}+2v_{2}+2v_{3}+2v_{4}+v_{5})-v_{2}-v_{3}-v_{4}=\frac{1}{5}(2v_{1}-v_{2}-v_{3}-v_{4}+2v_{5}),
\]
which, after sorting and sign normalization, $\{5;1,2,2,2,1\}$ is equivalent to $\{5;2,2,1,1,1\}$.

The symmetries involved are:
\begin{enumerate}
    \item \textbf{Multiplication by units modulo $p$}:
    If $k$ is an integer coprime with $p$, then
    $\{p;ka_{1},\ldots,ka_{n}\}$ represents the same lattice as
    $\{p;a_{1},\ldots,a_{n}\}$ (after an appropriate change of generator).

    \item \textbf{Independent coordinate sign changes}:
    Since the crosspolytope is invariant under replacing any $v_i$ by
    $-v_i$, the sign of each coefficient $a_i$ may be changed independently.
    Thus
    \[
    \{p;\varepsilon_1a_1,\ldots,\varepsilon_na_n\},
    \qquad \varepsilon_i\in\{-1,1\},
    \]
    represents an equivalent lattice configuration.

    \item \textbf{Coordinate permutations}:
    Reordering the coefficients corresponds to permuting the pairs of
    opposite vertices $\{\pm v_1\},\ldots,\{\pm v_n\}$, which gives an
    equivalent lattice configuration.
\end{enumerate}

To obtain a non-redundant classification and avoid redundant computation,
we introduce the concept of essential classification modulo an integer.

Let $p>1$ be an integer. Denote by
\[
I_p=
\left\{
0,1,\ldots,\left\lfloor\frac{p}{2}\right\rfloor
\right\}
\]
the set of minimal non-negative absolute representatives modulo $p$.
Let $\mathbb{Z}_p^{\times}$ be the multiplicative group of units modulo
$p$, i.e.,
\[
\mathbb{Z}_p^{\times}
=
\{k\in\{1,2,\ldots,p-1\}\mid \gcd(k,p)=1\}.
\]

For an integer $x$, let $\overline{x}$ denote the least non-negative
residue of $x$ modulo $p$, and define the canonical reduction map
\[
R(x)=\min\{\overline{x},p-\overline{x}\}.
\]
Then
\[
R(x)\in I_p
\]
for every $x\in\mathbb{Z}$, and
\[
R(x)=R(-x).
\]
Thus the map $R$ accounts for independent sign changes of the
coordinates.

\begin{definition}
Two vectors
\[
\mathbf{a}=(a_1,\ldots,a_n),\qquad
\mathbf{b}=(b_1,\ldots,b_n)
\]
in $I_p^n$ are said to be equivalent, denoted by
\[
\mathbf{a}\sim\mathbf{b},
\]
if there exist a unit $k\in\mathbb{Z}_p^{\times}$, a permutation
$\sigma\in S_n$, and signs
\[
\varepsilon_1,\ldots,\varepsilon_n\in\{-1,+1\}
\]
such that
\[
b_i\equiv
\varepsilon_i k a_{\sigma(i)}
\pmod p,
\qquad i=1,\ldots,n.
\]
Equivalently,
\[
\bigl(
R(ka_{\sigma(1)}),\ldots,R(ka_{\sigma(n)})
\bigr)
=
(b_1,\ldots,b_n).
\]
\end{definition}

\begin{definition}
For a vector
\[
\mathbf{a}=(a_1,\ldots,a_n)\in I_p^n,
\]
define its signature by
\[
\operatorname{signature}(\mathbf{a})
=
\min_{\mathrm{lex}}
\left\{
\operatorname{sort}
\bigl(
R(ka_1),\ldots,R(ka_n)
\bigr)
\;\middle|\;
k\in\mathbb{Z}_p^{\times}
\right\},
\]
where $\min_{\mathrm{lex}}$ denotes the lexicographically smallest
vector among all the vectors in the set, and $\operatorname{sort}$
arranges the entries in nondecreasing order.

Thus, the signature of $\mathbf{a}$ is the lexicographically smallest
sorted vector obtained by multiplication by units modulo $p$, followed
by canonical reduction and coordinate permutation.
\end{definition}
The signature serves as a complete invariant for the equivalence relation:
\begin{theorem}
For any $\mathbf{a},\mathbf{b}\in I_p^n$,
\[
\mathbf{a}\sim\mathbf{b}
\quad\Longleftrightarrow\quad
\operatorname{signature}(\mathbf{a})
=
\operatorname{signature}(\mathbf{b}).
\]
\end{theorem}

\begin{proof}
Suppose first that $\mathbf{a}\sim\mathbf{b}$. By Definition~3.1,
there exist a unit $k_0\in\mathbb{Z}_p^{\times}$, a permutation
$\sigma\in S_n$, and signs
\[
\varepsilon_1,\ldots,\varepsilon_n\in\{-1,+1\}
\]
such that
\[
b_i\equiv \varepsilon_i k_0 a_{\sigma(i)}
\pmod p,
\qquad i=1,\ldots,n.
\]
Since $R(x)=R(-x)$, it follows that
\[
b_i=R(k_0a_{\sigma(i)}),
\qquad i=1,\ldots,n.
\]

For any $k\in\mathbb{Z}_p^{\times}$, we therefore have
\[
R(kb_i)
=
R(kk_0a_{\sigma(i)}),
\qquad i=1,\ldots,n.
\]
As $k$ runs through $\mathbb{Z}_p^{\times}$, so does $kk_0$.
Moreover, sorting removes the effect of the permutation $\sigma$.
Hence the sets of sorted vectors occurring in the definitions of
$\operatorname{signature}(\mathbf{a})$ and
$\operatorname{signature}(\mathbf{b})$ are identical. Therefore,
\[
\operatorname{signature}(\mathbf{a})
=
\operatorname{signature}(\mathbf{b}).
\]

Conversely, suppose that
\[
\operatorname{signature}(\mathbf{a})
=
\operatorname{signature}(\mathbf{b}).
\]
By Definition~3.2, there exist
$k_1,k_2\in\mathbb{Z}_p^{\times}$ such that
\[
\operatorname{sort}
\bigl(
R(k_1a_1),\ldots,R(k_1a_n)
\bigr)
=
\operatorname{sort}
\bigl(
R(k_2b_1),\ldots,R(k_2b_n)
\bigr).
\]
Hence there exists a permutation $\sigma\in S_n$ such that
\[
R(k_1a_{\sigma(i)})
=
R(k_2b_i),
\qquad i=1,\ldots,n.
\]
By the definition of $R$, for each $i$ there exists
$\varepsilon_i\in\{-1,+1\}$ such that
\[
k_1a_{\sigma(i)}
\equiv
\varepsilon_i k_2b_i
\pmod p.
\]
Since $k_2$ is invertible modulo $p$, this is equivalent to
\[
b_i
\equiv
\varepsilon_i k_1k_2^{-1}a_{\sigma(i)}
\pmod p,
\qquad i=1,\ldots,n,
\]
where the signs $\varepsilon_i$ may be replaced by their inverses,
which are equal to themselves.

Setting
\[
k=k_1k_2^{-1}\in\mathbb{Z}_p^{\times},
\]
Definition~3.1 gives
\[
\mathbf{a}\sim\mathbf{b}.
\]
This proves the result.
\end{proof}

Based on this theory, we can formulate an algorithm for essential classification.
\begin{algorithm}
\caption{Essential Classification}
\label{alg:essential_classification}
\begin{algorithmic}[1]
\State \textbf{Input:} A finite set $S\subset\mathcal{I}_{p}^{n}$ of candidate vectors.
\State \textbf{Output:} A complete set of distinct equivalence class representatives for $S$.
\State Initialize an empty dictionary $\mathcal{D}$ that maps signatures to representative vectors.
\For{each vector $\mathbf{a}\in S$}
    \State Compute its signature $\mathbf{s}=\operatorname{signature}(\mathbf{a})$ according to Definition~3.2.
    \If{$\mathbf{s}$ is not already a key in $\mathcal{D}$}
        \State Add the mapping $\mathbf{s}\mapsto\mathbf{a}$ to $\mathcal{D}$.
        \State The vector $\mathbf{a}$ is retained as a representative of this equivalence class.
    \EndIf
\EndFor
\State \textbf{Return} the set of values in $\mathcal{D}$.
\end{algorithmic}
\end{algorithm}

By Theorem 3.3, two vectors belong to the same equivalence class if and only if they have the same signature. Therefore, the signature provides a complete invariant for the equivalence relation defined above.

Algorithm 1 uses this characterization to eliminate redundant representations from the set of candidate vectors. For each vector \(\mathbf{a}\in S\), its signature is computed according to Definition 3.2. If the signature has not appeared previously, the vector \(\mathbf{a}\) is retained as a representative of the corresponding equivalence class. If the same signature has already been encountered, the vector is regarded as another representation of an equivalence class that has already been recorded and is therefore discarded.

Consequently, Algorithm 1 returns exactly one representative from each equivalence class represented in \(S\). Notice that the representative retained for a given equivalence class depends on the order in which the elements of \(S\) are processed. Thus, the retained vector itself is not canonical; the signature is the canonical invariant used to identify the equivalence class.

In our application, essential classification is applied only to the Case 1 enumeration. After the Case 1 candidates have been reduced to distinct equivalence classes, the resulting representatives are used in the subsequent classification procedure. For the remaining cases, we retain the corresponding raw lattice data, since the equivalence reduction described in this section is specifically designed for the parameterization of Case 1.

\section{The Complete Recursive Algorithm}
Based on the theoretical results established in Sections 2 and 3, we now construct a recursive procedure for the classification of \(n\)-dimensional (free) admissible lattices. The procedure uses a complete classification in dimension \(n-1\) as its input and separates the \(n\)-dimensional problem into two complementary cases.

The classification consists of two phases:
\begin{enumerate}
    \item \textbf{Phase I: Case 1 enumeration.}
    We enumerate the (free) admissible lattices for which
    \[
    \Lambda'=[v_1,\ldots,v_{n-1}].
    \]

    \item \textbf{Phase II: Verification of the remaining cases.}
    We consider the cases for which
    \[
    L_0=[v_1,\ldots,v_{n-1}]
    \]
    is a proper sublattice of the corresponding \((n-1)\)-dimensional (free) admissible lattice \(\Lambda'\), that is,
    \[
    [\Lambda':L_0]>1.
    \]
\end{enumerate}

The theoretical results in Section 2 provide the finite criteria used in both phases, while the essential classification developed in Section 3 is used only to remove redundant representations arising in Case 1.

\begin{remark}
In the discussion of Case 1 in Section 2, cases with some
\[
a_i=0,\qquad 1\le i\le n-1,
\]
were not considered explicitly, since such cases reduce to the corresponding lower-dimensional problem and are therefore covered by the lower-dimensional classification.

For the computational enumeration, however, we retain the cases \(a_i=0\). These cases correspond to natural embeddings of lower-dimensional solutions into dimension \(n\): a solution in dimension \(n-1\) gives a corresponding Case 1 vector in dimension \(n\) by adjoining a zero coordinate. Therefore, allowing zero coefficients in the Case 1 enumeration provides a uniform procedure and ensures that all such embedded solutions are included in the computed list.
\end{remark}
\subsection{Phase I: Case 1 Enumeration}
In the first phase, we enumerate all Case 1 lattices of the form
\[
[v_1,\ldots,v_{n-1},\{p;a_1,\ldots,a_n\}]
\]
that satisfy the admissibility condition. By Theorem~2.2, we have $|a_n|=1$. Replacing the extension vector
by its negative if necessary, we may therefore assume that
\[
a_n=1.
\]
For each fixed \(p\), by replacing the coefficients \(a_1,\ldots,a_{n-1}\) by their minimal non-negative absolute representatives modulo \(p\), we may take
\[
a_i\in I_p = \{0,1,\ldots,\lfloor p/2\rfloor\}, \qquad i=1,\ldots,n-1.
\]
Moreover, since permutations of \(v_1,\ldots,v_{n-1}\) preserve the Case 1 form, we may impose the ordering
\[
a_1\le a_2\le\cdots\le a_{n-1}.
\]
We thereby obtain a finite set of candidate vectors for each fixed \(p\). Each candidate is then tested using condition (2.3) in the free case and condition (2.3\('\)) in the non-free case.

\begin{algorithm}[H]
\caption{Phase I: Case 1 Enumeration}
\label{alg:phase1}
\begin{algorithmic}[1]

\State \textbf{Input:} $n$, with
\[
p_{\max}
=
\left\lceil \min\{n!,B(n)\}\right\rceil-1.
\]

\State \textbf{Output:} A set $\mathcal{V}_{\mathrm{ess}}$ containing one representative from each equivalence class of Case 1 (free) admissible vectors.

\State Initialize $\mathcal{V}_{\mathrm{raw}}\gets\varnothing$.

\State \textbf{Precomputation:} For each integer
$2\leq p\leq p_{\max}$, compute
\[
\operatorname{Precomp}_p[a][x]
=
\min\{ax\bmod p,\;p-(ax\bmod p)\}
\]
for
\[
0\leq a\leq\lfloor p/2\rfloor,
\qquad
1\leq x\leq\lfloor p/2\rfloor.
\]

\State \textbf{Enumerate:} For each integer
$2\leq p\leq p_{\max}$, generate all non-decreasing tuples
$(a_1,\ldots,a_{n-1})$ satisfying
\[
0\leq a_1\leq\cdots\leq a_{n-1}
\leq\lfloor p/2\rfloor,
\]
and set $a_n=1$.

\State \textbf{Test:} For each tuple and each
\[
1\leq x\leq\lfloor p/2\rfloor,
\]
check
\[
\sum_{i=1}^{n-1}\operatorname{Precomp}_p[a_i][x]+x>p
\qquad\text{(free case)}
\]
or
\[
\sum_{i=1}^{n-1}\operatorname{Precomp}_p[a_i][x]+x\geq p
\qquad\text{(non-free case)}.
\]
If the corresponding condition is satisfied for every $x$, add
\[
\{p;a_1,\ldots,a_{n-1},1\}
\]
to $\mathcal{V}_{\mathrm{raw}}$.

\State \textbf{Classify:} Apply Algorithm~1 to
$\mathcal{V}_{\mathrm{raw}}$ to obtain
$\mathcal{V}_{\mathrm{ess}}$.

\end{algorithmic}
\end{algorithm}
The enumeration in Algorithm~\ref{alg:phase1} is finite by
Theorem~2.5. In dimension $6$,
\[
p_{\max}
=
\left\lceil \min\{6!,B(6)\}\right\rceil-1
=687.
\]

For a fixed $p$, the number of non-decreasing tuples
\[
0\leq a_1\leq\cdots\leq a_{n-1}
\leq\left\lfloor\frac{p}{2}\right\rfloor
\]
is
\[
\binom{\lfloor p/2\rfloor+n-1}{n-1}.
\]
Thus, a direct enumeration becomes computationally expensive when
$p$ is large. To reduce the computational cost, we precompute the
values of $\operatorname{Precomp}_p[a][x]$ and use early termination
whenever a candidate tuple fails condition (2.3) or condition
(2.3\('\)).

The ordering
\[
a_1\leq a_2\leq\cdots\leq a_{n-1}
\]
also eliminates permutations of the coefficients at the enumeration
stage.

After all Case~1 candidates have been obtained, Algorithm~1 is applied
to identify equivalent representations and obtain the essential
representative set $V_{\mathrm{ess}}$.

For \(n=6\), the complete enumeration of Case 1 was carried out using MATLAB. Since the computations for different values of \(p\) are independent, they can be performed in parallel. In our computation, the workload was distributed among three computers, and the complete verification was finished in less than 4 days.
\subsection{Phase II: Verification of the Remaining Cases}
We now consider the remaining cases. Let
\[
L_0=[v_1,\ldots,v_{n-1}],
\]
and let $\Lambda'$ be an $(n-1)$-dimensional (free) admissible
lattice containing $L_0$. Set
\[
d=[\Lambda':L_0].
\]
Case 1 corresponds to $d=1$. We therefore consider in Phase II
the remaining cases for which
\[
d>1.
\]

For each such lattice $\Lambda'$, choose a basis
\[
B'=(v_1',\ldots,v_{n-1}')
\]
of $\Lambda'$. Since the $(n-1)$-dimensional classification is
assumed to be complete, all possible lattices $\Lambda'$, together
with their corresponding basis data, are known from the
classification in dimension $n-1$.

For each $\Lambda'$, we enumerate extension vectors of the form
\[
v=\frac{1}{p}
(a_1v_1+\cdots+a_{n-1}v_{n-1}+a_nv_n).
\]
By Lemma~2.7 and Corollary~2.8, it suffices to consider
\[
1\le p<B(n),\qquad
a_n>0,\qquad
a_n\mid\gcd(p,d),
\]
and
\[
0\le a_i<p,\qquad i=1,\ldots,n-1,
\]
subject to the primitive condition
\[
\gcd(p,a_1,\ldots,a_n)=1.
\]
Unlike in Case~1, the coefficient $a_n$ cannot in general be assumed
to be equal to $1$.

For each candidate vector $v$, we first verify that
\[
v_n\in[\Lambda',v].
\]
Since $a_n\mid p$, this condition is equivalent to
\[
-\frac{1}{a_n}
(a_1v_1+\cdots+a_{n-1}v_{n-1})
\in\Lambda'.
\]
Candidates that do not satisfy this condition are discarded.
The remaining candidates are then tested for (free) admissibility
using the finite criterion derived from (2.5).

\begin{algorithm}[H]
\caption{Phase II: Verification of the Remaining Cases}
\label{alg:phase2}
\begin{algorithmic}[1]

\State \textbf{Input:} $n$, complete basis list
$\mathcal{B}_{n-1}$ of $(n-1)$-dimensional (free) admissible lattices.

\State \textbf{Output:} All $n$-dimensional (free) admissible lattices arising from the remaining cases.

\State $\mathcal{S}_{\mathrm{other}}\leftarrow\emptyset$.

\State Set
\[
L_0=[v_1,\ldots,v_{n-1}].
\]

\For{$B'\in\mathcal{B}_{n-1}$ with
$L_0\subsetneq\Lambda'=[B']$}

    \State Compute
    \[
    d=[\Lambda':L_0].
    \]

    \For{each integer $p$ satisfying $1\leq p<B(n)$}

        \State Generate all primitive tuples
        $(a_1,\ldots,a_n)$ satisfying
        \[
        0\leq a_i<p,\qquad i=1,\ldots,n-1,
        \]
        \[
        a_n>0,
        \qquad
        a_n\mid\gcd(p,d).
        \]

        \For{each such tuple $(a_1,\ldots,a_n)$}

            \State Set
            \[
            v=\frac{1}{p}
            (a_1v_1+\cdots+a_{n-1}v_{n-1}+a_nv_n).
            \]

            \If{$v_n\notin[\Lambda',v]$}
                \State \textbf{continue}.
            \EndIf

            \State Determine the finite bounds
$b_1,\ldots,b_{n-1}$ recursively from~(2.7).

            \State Check all integer tuples
            $(x_1,\ldots,x_{n-1},x)$ satisfying
            \[
            |x_i|\leq b_i,
            \qquad i=1,\ldots,n-1,
            \]
            and
            \[
            0<|a_nx|<p.
            \]

            \If{the finite test derived from~(2.5) is satisfied for the
corresponding free or ordinary admissibility condition }
                \State
                $\mathcal{S}_{\mathrm{other}}
                \leftarrow
                \mathcal{S}_{\mathrm{other}}
                \cup\{[\Lambda',v]\}$.
            \EndIf

        \EndFor
    \EndFor
\EndFor

\State \textbf{Return} $\mathcal{S}_{\mathrm{other}}$.

\end{algorithmic}
\end{algorithm}
The verification procedure is essentially the same for the free
and ordinary lattice crosspolytope problems. In the free case,
inequality (2.5) with
\[
\leq 1
\]
is used to detect lattice points in the crosspolytope, and the
only permitted solutions are those corresponding to the origin
and the vertices. In the ordinary lattice crosspolytope case,
boundary lattice points are allowed, so only solutions satisfying
the strict inequality
\[
<1
\]
need to be excluded. Thus, the same finite verification procedure
applies to both problems, with only the final admissibility test
being changed.

The range
\[
0<|a_nx|<p
\]
is finite, and for each admissible value of $x$, the bounds $b_i$
obtained recursively from~(2.7) give finite ranges for
$x_1,\ldots,x_{n-1}$. Hence the Phase~II verification is finite.
\begin{theorem}
Given a complete classification of the $(n-1)$-dimensional
(free) admissible lattices associated with the corresponding
$(n-1)$-dimensional lattice crosspolytope, Algorithms~\ref{alg:phase1}
and~\ref{alg:phase2} produce a complete and correct classification
of the $n$-dimensional (free) admissible lattices.
\end{theorem}

\begin{proof}
We first prove completeness. Let $\Lambda$ be an $n$-dimensional
(free) admissible lattice associated with the lattice crosspolytope
$O$, and set
\[
H=\operatorname{span}_{\mathbb{R}}
\{v_1,\ldots,v_{n-1}\},
\qquad
\Lambda'=\Lambda\cap H.
\]
As shown in Section~2, $\Lambda'$ is an $(n-1)$-dimensional
(free) admissible lattice. Let
\[
L_0=[v_1,\ldots,v_{n-1}],
\qquad
d=[\Lambda':L_0].
\]

If $d=1$, then $\Lambda'=L_0$, and hence $\Lambda$ belongs to
Case~1. By Theorem~2.2, $|a_n|=1$. Replacing the extension vector
by its negative if necessary, we may therefore take $a_n=1$, so that
\[
v=
\frac{1}{p}
\left(
a_1v_1+\cdots+a_{n-1}v_{n-1}+v_n
\right).
\]
Conditions~(2.3) and~(2.3') give the corresponding finite
admissibility tests. Therefore, this case is considered in
Algorithm~2. The essential classification in Section~3 removes only
equivalent representations, so at least one representative of each
equivalence class is retained.

Suppose now that $d>1$. Since the classification in dimension
$n-1$ is assumed to be complete, the lattice $\Lambda'$ occurs
in the basis list $\mathcal{B}_{n-1}$ used in
Algorithm~\ref{alg:phase2}. By Theorem~2.9, there exists an
extension vector
\[
v=\frac{1}{p}
(a_1v_1+\cdots+a_{n-1}v_{n-1}+a_nv_n)
\]
such that
\[
\Lambda=[\Lambda',v],
\]
where
\[
1\leq p<B(n),\qquad
a_n>0,\qquad
a_n\mid\gcd(p,d),
\]
and
\[
0\leq a_i<p,\qquad i=1,\ldots,n-1,
\]
with the primitive condition satisfied. Hence this vector occurs
among the candidates enumerated in Algorithm~\ref{alg:phase2}.
Moreover, since $v_n\in\Lambda=[\Lambda',v]$, it passes the
vertex-inclusion test. Finally, since $\Lambda$ is (free)
admissible, it also passes the finite admissibility test derived
from (2.5). Thus, every $n$-dimensional (free) admissible lattice
is obtained in one of the two phases.

It remains to prove correctness. In Phase~I, conditions (2.3)
and (2.3\('\)) are equivalent to the corresponding admissibility
conditions by the results of Section~2. Hence every lattice
accepted by Algorithm~\ref{alg:phase1} is (free) admissible.

In Phase~II, the condition
\[
v_n\in[\Lambda',v]
\]
ensures that all prescribed vertices
$\pm v_1,\ldots,\pm v_n$ belong to the candidate lattice.
For the free lattice crosspolytope problem, inequality (2.5)
detects all lattice points in $O$, and the candidate is accepted
only if the corresponding integer solutions represent the origin
or the vertices. For the ordinary lattice crosspolytope problem,
the strict version of (2.5) detects all nonzero lattice points in
the interior of $O$, and the candidate is accepted only if no such
point exists. The finite bounds derived in Section~2 ensure that
all relevant integer tuples are checked. 

Hence every lattice accepted by Algorithm~3 is (free) admissible,
and the finite bounds derived in Section~2 ensure that no relevant
integer tuple is omitted. Therefore, Algorithms~2 and~3 produce a
complete and correct classification.
\end{proof}

\subsection{Implementation}

The computational procedures described above were implemented in
MATLAB for the classifications carried out in this paper. The
implementation uses vectorized operations, precomputation of
$\operatorname{Precomp}_p$, and parallelization over different
values of $p$ where applicable. Early termination is applied whenever
a candidate fails the corresponding admissibility test.

In Phase II, the divisibility condition
\[
a_n\mid\gcd(p,d)
\]
and the vertex-inclusion test
\[
v_n\in[\Lambda',v]
\]
are applied before the complete admissibility verification in order
to discard impossible candidates.

The same computational framework can be applied to both the free and
ordinary lattice crosspolytope problems. In the free case, the
verification based on~(2.5) excludes all lattice points in the
crosspolytope other than the origin and the prescribed vertices. In
the ordinary lattice crosspolytope case, only nonzero interior lattice
points need to be excluded, and hence the strict version of~(2.5) is
used. Apart from this difference in the final admissibility test, the
enumeration and verification framework is the same for the two
problems.

\section{Complete Classification of Free Admissible Lattices in Dimension 5}
In this section, we apply the recursive framework developed in the
preceding sections to the free lattice crosspolytope problem in
dimension~5.  Starting from the complete classification in dimension~4,
we obtain a complete classification of the five-dimensional free
admissible lattices.

The computation naturally separates into Case~1, in which the natural
four-dimensional section satisfies
\[
\Lambda'
=
\Lambda\cap
\operatorname{span}_{\mathbb R}\{v_1,v_2,v_3,v_4\}
=
L_0,
\qquad
L_0=[v_1,v_2,v_3,v_4],
\]
and the remaining cases, in which
\[
L_0\subsetneq\Lambda'.
\]
The resulting classification is summarized in the following theorem.

\begin{theorem}\label{thm:5d-classification}
Up to the signed permutation equivalence induced by the symmetries of
the five-dimensional crosspolytope, there are exactly
\[
85
\]
five-dimensional free admissible lattices containing
\[
L=[v_1,v_2,v_3,v_4,v_5].
\]

Among these, exactly \(83\) equivalence classes admit a Case~1
representation
\[
\Lambda=
\left[
v_1,v_2,v_3,v_4,
\frac{1}{p}
(a_1v_1+a_2v_2+a_3v_3+a_4v_4+v_5)
\right].
\]

The remaining two equivalence classes may be represented by
\[
\Lambda_A=
\left[
v_1,v_2,v_3,
\frac12(v_2+v_3+v_4),
\frac12(v_1+v_3+v_5)
\right]
\]
and
\[
\Lambda_B=
\left[
v_1,v_2,v_3,
\frac12(v_2+v_3+v_4),
\frac14(v_1+v_2+2v_3+v_5)
\right].
\]

Moreover,
\[
\Lambda_A/L\cong C_2\times C_2,
\qquad
\Lambda_B/L\cong C_4\times C_2.
\]
In particular, neither of these two lattices is equivalent to a
Case~1 lattice.
\end{theorem}
\begin{remark}
The \(83\) Case~1 classes consist of the \(78\) representatives
obtained by Bantegnie under the restriction that all relevant
coefficients are nonzero, together with the five additional
representatives
\[
\{2;0,0,1,1,1\},\quad
\{2;0,1,1,1,1\},\quad
\{3;0,1,1,1,1\},
\]
\[
\{4;0,1,1,2,1\},\quad
\{5;0,1,2,2,1\}.
\]
These additional cases arise from allowing zero coefficients and may
be viewed as natural embeddings of lower-dimensional solutions.
\end{remark}
\begin{proof}
Let
\[
L=[v_1,v_2,v_3,v_4,v_5],
\qquad
H=\operatorname{span}\{v_1,v_2,v_3,v_4\},
\]
and let
\[
\Lambda'=\Lambda\cap H,
\qquad
L_0=[v_1,v_2,v_3,v_4].
\]
Set
\[
d=[\Lambda':L_0].
\]
By Theorem~2.9, every five-dimensional free admissible lattice
containing $L$ can be written as
\[
\Lambda=[\Lambda',v],
\]
where
\[
v=
\frac{1}{p}
(a_1v_1+a_2v_2+a_3v_3+a_4v_4+a_5v_5),
\]
subject to the finite conditions derived in Section~2.

We divide the proof into two cases.

\medskip
\noindent
\textit{Case 1: \(d=1\).}
In this case
\[
\Lambda'=L_0,
\]
and hence
\[
\Lambda=
\left[
v_1,v_2,v_3,v_4,
\frac{1}{p}
(a_1v_1+a_2v_2+a_3v_3+a_4v_4+a_5v_5)
\right].
\]
By Theorem~2.2, $|a_5|=1$. After replacing the last generator by
its negative if necessary, we may therefore take
\[
a_5=1.
\]
Thus every Case~1 lattice is represented by
\[
\left[
v_1,v_2,v_3,v_4,
\{p;a_1,a_2,a_3,a_4,1\}
\right].
\]

By Theorem~2.5,
\[
p<\min\{5!,B(5)\}=120,
\]
so it is sufficient to consider
\[
2\le p\le119.
\]
For each such \(p\), condition~(2.3) gives a finite and exact test for
free admissibility.  Exhaustive enumeration, followed by the essential
classification described in Section~3, yields exactly \(83\)
inequivalent Case~1 lattices.

Among these \(83\) classes, \(78\) coincide with the representatives
obtained by Bantegnie under the nonzero-coefficient restriction.  The
remaining five are
\[
\{2;0,0,1,1,1\},\quad
\{2;0,1,1,1,1\},\quad
\{3;0,1,1,1,1\},
\]
\[
\{4;0,1,1,2,1\},\quad
\{5;0,1,2,2,1\},
\]
which arise from allowing zero coefficients and correspond to natural
embeddings of lower-dimensional solutions.

\medskip
\noindent
\textit{Remaining cases: \(d>1\).}
The four-dimensional free lattice crosspolytope problem is completely
classified.  Hence, up to the symmetries of the four-dimensional
crosspolytope, the nonstandard section \(\Lambda'\) is one of the five
possibilities
\[
\Lambda'=
\left[
v_1,v_2,v_3,
\frac{1}{q}
(c_1v_1+c_2v_2+c_3v_3+v_4)
\right],
\]
where
\[
(q;c_1,c_2,c_3)
\in
\{
(2;0,1,1),
(2;1,1,1),
(3;1,1,1),
(4;2,1,1),
(5;2,2,1)
\}.
\]
In these cases,
\[
d=[\Lambda':L_0]=q.
\]

Let
\[
v=
\frac{1}{p}
(a_1v_1+a_2v_2+a_3v_3+a_4v_4+a_5v_5).
\]
The divisibility result of Section~2 gives
\[
a_5\mid \gcd(p,q),
\]
and
\[
[\Lambda:L]=\frac{pq}{a_5}.
\]
For the five-dimensional free case, we use the known bound
\[
[\Lambda:L]\le 41.
\]
we obtain
\[
\frac{pq}{a_5}\le41.
\]
Thus only finitely many pairs \((p,a_5)\) have to be considered.

The condition \(v_5\in\Lambda\) is equivalent to
\[
-\frac{1}{a_5}
(a_1v_1+a_2v_2+a_3v_3+a_4v_4)\in\Lambda',
\]
which, for the above representation of \(\Lambda'\), becomes
\[
a_i\equiv c_i a_4\pmod{a_5},
\qquad i=1,2,3.
\]
Together with the bound
\[
\frac{pq}{a_5}\le 41,
\]
the residue normalization
\[
0\le a_i<p,\qquad i=1,2,3,4,
\]
and the primitive representation condition, these congruences reduce
the problem to a finite set of candidates.

For $t\in\mathbb{R}$, let
\[
\|t\|_{\mathbb Z}
=
\min_{m\in\mathbb Z}|t-m|
\]
denote the distance from $t$ to the nearest integer.
For each candidate, free admissibility is tested by the criterion
derived from~(2.5).  In the present notation this is equivalent to
requiring
\[
\sum_{i=1}^{3}
\left\|
\frac{a_i x}{p}-\frac{c_i r}{q}
\right\|_{\mathbb Z}
+
\left\|
\frac{a_4x}{p}-\frac{r}{q}
\right\|_{\mathbb Z}
+
\frac{a_5x}{p}
>1
\]
for every
\[
r=0,\ldots,q-1
\]
and
\[
1\le x\le
\left\lfloor\frac{p-1}{a_5}\right\rfloor.
\]
By central symmetry, it is sufficient to consider positive $x$.
The condition
\[
0<a_5x<p
\]
is therefore equivalent to
\[
1\le x\le
\left\lfloor\frac{p-1}{a_5}\right\rfloor.
\]
The computation is performed in exact integer arithmetic, so no
floating-point tolerance is involved.

The exhaustive search generates $3,303,669$ candidates. After applying
only symmetry reductions that preserve the corresponding fixed
four-dimensional section $\Lambda'$, $1,193,430$ candidates remain
to be tested, of which $2,872$ satisfy the free admissibility
condition.
These survivors are then classified under the full signed permutation
group of the five-dimensional crosspolytope.

To perform this final classification, we use the finite quotient
\[
H_\Lambda=\Lambda/L
\subset(\mathbb Q/\mathbb Z)^5.
\]
For each candidate, \(H_\Lambda\) is represented with common
denominator
\[
N=\operatorname{lcm}(p,q),
\]
and a canonical representative of the finite subgroup $H_\Lambda$ is
obtained by taking the lexicographically least representation among
all of its images under signed coordinate permutations.  This reduces the \(2,872\) surviving representations to
exactly \(48\) equivalence classes arising from the remaining-case
enumeration.

These \(48\) classes need not be disjoint from the Case~1
classification, because the distinction between Case~1 and the
remaining cases depends on the chosen coordinate section, whereas
lattice equivalence allows all signed permutations of the coordinates.
We therefore compare the \(48\) canonical quotient groups with the
\(83\) Case~1 quotient groups using the same global canonicalization.

Exactly \(46\) of the \(48\) remaining-case classes are equivalent to
classes already occurring in Case~1.  The remaining two classes are
represented by
\[
\Lambda_A=
\left[
v_1,v_2,v_3,
\frac12(v_2+v_3+v_4),
\frac12(v_1+v_3+v_5)
\right]
\]
and
\[
\Lambda_B=
\left[
v_1,v_2,v_3,
\frac12(v_2+v_3+v_4),
\frac14(v_1+v_2+2v_3+v_5)
\right].
\]
Consequently, the complete classification contains
\[
83+(48-46)=85
\]
equivalence classes.

Finally, these two additional classes cannot be equivalent to a
Case~1 lattice.  Indeed, for a Case~1 lattice the quotient
\[
\Lambda/L
\]
is cyclic, since it is generated by
\[
\frac1p(a_1,a_2,a_3,a_4,1),
\]
and therefore
\[
|\Lambda/L|=\exp(\Lambda/L).
\]
On the other hand,
\[
|\Lambda_A/L|=4,
\qquad
\exp(\Lambda_A/L)=2,
\]
so that
\[
\Lambda_A/L\cong C_2\times C_2,
\]
whereas
\[
|\Lambda_B/L|=8,
\qquad
\exp(\Lambda_B/L)=4,
\]
and hence
\[
\Lambda_B/L\cong C_4\times C_2.
\]
Thus neither lattice is equivalent to a Case~1 lattice, and the two
are mutually inequivalent since their quotient groups have different
orders.

This proves that there are exactly \(85\) equivalence classes of
five-dimensional free admissible lattices.
\end{proof}
\begin{table}[ht]
\centering
\caption{Enumeration of the five-dimensional free remaining cases.}
\begin{tabular}{lr}
\hline
Stage & Number of candidates \\
\hline
Generated candidates & 3,303,669 \\
After safe symmetry reduction & 1,193,430 \\
Free admissible survivors & 2,872 \\
Remaining-case equivalence classes & 48 \\
Classes overlapping Case~1 & 46 \\
Genuinely new classes & 2 \\
\hline
\end{tabular}
\end{table}
As an independent check, the minimum value of
\[
\sum_{i=1}^{5}\|x_i\|_{\mathbb Z}
\]
over all nonzero elements
\[
(x_1,\ldots,x_5)+\mathbb Z^5
\in \Lambda_A/L
\]
is $3/2$, while the corresponding minimum for $\Lambda_B/L$ is
$5/4$. Hence both lattices satisfy the free admissibility condition
strictly.

The same recursive framework also applies to the ordinary lattice
crosspolytope problem. However, we do not pursue a complete
classification of the ordinary case in dimension~5 here. We record
below only the computational results obtained for Case~1.

\begin{remark}
For the ordinary lattice crosspolytope problem in dimension~5,
we record only the computational results for Case~1.
The complete Case~1 enumeration was carried out for
\[
2\leq p\leq119,
\]
as guaranteed by Theorem~2.5. After applying the essential
classification described in Section~3, the enumeration yields
572 representatives of equivalence classes.

Bantegnie~\cite{bantegnie1967} gives one example for each feasible value
of \(p\), with \(1\leq p\leq48\). We found that the example given for
\(p=35\), namely
\[
(35;17,14,5,3,1),
\]
is not admissible. Indeed, taking
\[
x=2,\qquad x_1=x_2=1,\qquad x_3=x_4=0
\]
gives the lattice point
\[
-\frac{1}{35}v_1
-\frac{7}{35}v_2
+\frac{10}{35}v_3
+\frac{6}{35}v_4
+\frac{2}{35}v_5,
\]
whose \(\ell^1\)-norm is
\[
\frac{26}{35}<1.
\]
Thus, this lattice point lies in the interior of the corresponding
crosspolytope, contradicting the admissibility of
\((35;17,14,5,3,1)\).

Our Case~1 enumeration shows that the admissible vectors
corresponding to \(p=35\) are
\[
(35;3,8,13,15,1)
\quad\text{and}\quad
(35;6,8,10,13,1).
\]
\end{remark}

\section{New Results in Dimension 6}

In dimension~6, we apply the Case~1 part of the recursive framework
developed above. This yields new computational results for the
six-dimensional lattice crosspolytope problem and provides further
progress toward the higher-dimensional classification problem.

\subsection{Existence Thresholds for Dimension 6}

We apply the Case~1 enumeration developed in Sections~2--4 to the
six-dimensional lattice crosspolytope problem. We determine the exact
existence thresholds for both the free and ordinary problems within
Case~1 and obtain the complete Case~1 enumeration in dimension~6.

\begin{theorem}
Consider the $6$-dimensional Case~1 lattice
\[
\Lambda=
[v_1,\ldots,v_5,\{p;a_1,\ldots,a_5,1\}].
\]
Then the following statements hold.

\begin{enumerate}
\item[\rm (1)] \textbf{Free case.}
No free admissible lattice of the above form exists for
\[
p\in
\{165,168,169,173,\ldots,177,179,180,182,\ldots,193\}
\cup\{p\geq195\}.
\]
In particular,
\[
p_6^*=194
\]
is the smallest integer such that no free admissible lattice exists
for any $p>p_6^*$.

\item[\rm (2)] \textbf{Ordinary case.}
No admissible lattice of the above form exists for
\[
p\in
\{188,191,193,197,\ldots,203,205,\ldots,209\}
\cup\{p\geq211\}.
\]
In particular,
\[
p_6=210
\]
is the smallest integer such that no admissible lattice exists
for any $p>p_6$.
\end{enumerate}

These values extend the results in Table~1 to dimension~6.
\end{theorem}

\begin{table}[H]
\centering
\caption{Case~1 existence thresholds $p_n^*$ and $p_n$ for
$2\le n\le 6$.}
\label{tab:thresholds}
\begin{tabular}{c|ccccc}
\hline
Dimension \(n\) & 2 & 3 & 4 & 5 & 6 \\
\hline
\(p_n^*\) & 1 & 2 & 5 & 41 & 194 \\
\(p_n\) & 2 & 4 & 16 & 48 & 210 \\
\hline
\end{tabular}
\end{table}

\begin{proof}
We apply the Case~1 enumeration to dimension~$6$.
By Theorem~2.5,
\[
p<\min\{6!,B(6)\}.
\]
Since
\[
B(6)\approx687.543<6!=720,
\]
it suffices to consider
\[
2\leq p\leq687,
\]
apart from the trivial case $p=1$.

By Theorem~2.2, $|a_6|=1$. Replacing the extension vector by its
negative if necessary, we may therefore take
\[
a_6=1.
\]
For each $p=2,\ldots,687$, we exhaustively enumerate
all non-decreasing tuples
\[
(a_1,\ldots,a_5)
\]
satisfying
\[
0\leq a_1\leq\cdots\leq a_5
\leq\left\lfloor\frac{p}{2}\right\rfloor.
\]
For each candidate
\[
(p;a_1,\ldots,a_5,1),
\]
condition~(2.3) is checked for the free case and
condition~(2.3') for the ordinary case, for every
\[
x=1,\ldots,\left\lfloor\frac{p}{2}\right\rfloor.
\]
Thus the enumeration determines exactly the values of $p$
for which Case~1 free or ordinary admissible vectors exist.

For the free case, the computation shows that no Case~1 free
admissible lattice exists for
\[
p\in
\{165,168,169,173,\ldots,177,179,180,182,\ldots,193\}
\cup\{p\geq195\}.
\]
On the other hand,
\[
(194;35,61,75,81,91,1)
\]
is free admissible. Hence
\[
p_6^*=194.
\]

For the ordinary case, the computation shows that no Case~1
admissible lattice exists for
\[
p\in
\{188,191,193,197,\ldots,203,205,\ldots,209\}
\cup\{p\geq211\}.
\]
Moreover,
\[
(210;15,27,37,85,93,1)
\]
is admissible. Therefore,
\[
p_6=210.
\]

For $195\le p\le687$ in the free case and
$211\le p\le687$ in the ordinary case, nonexistence follows from the
exhaustive enumeration. For $p\ge688$, nonexistence in both cases
follows directly from Theorem~2.5.
\end{proof}

In addition to the existence thresholds, we have obtained the
complete classification of the Case 1 admissible lattices in
dimension 6. The number of solutions is large, and therefore we
present only summary statistics in this paper.

\begin{remark}
Our Case~1 enumeration, followed by the essential classification of
Section~3, yields $108,986$ representatives of equivalence classes
in the free case with
\[
2\leq p\leq194,
\]
and $410,366$ representatives of equivalence
classes in the ordinary case with
\[
2\leq p\leq210.
\]

The complete computational data for dimensions 5 and 6, including the corresponding admissible vectors, the distribution with respect to $p$, and the MATLAB source code used for the verification, are publicly available on Zenodo \cite{wang2026data}.
\end{remark}

\section{Conclusion and Open Problems}

In this paper, we have studied the (free) lattice crosspolytope
problem through a recursive framework based on the classification
of admissible lattices in lower dimensions. Our main contributions
can be summarized as follows.

First, we established a recursive classification framework that
reduces the $n$-dimensional problem to the classification in
dimension $n-1$. For an $n$-dimensional (free) admissible lattice
$\Lambda$, we consider the natural section
\[
\Lambda'=
\Lambda\cap
\operatorname{span}_{\mathbb{R}}
\{v_1,\ldots,v_{n-1}\}.
\]
Writing
\[
L_0=[v_1,\ldots,v_{n-1}]
\]
and
\[
d=[\Lambda':L_0],
\]
the classification separates naturally into two cases.
When $d=1$, we obtain Case~1, for which Theorem~2.2 reduces the
extension vector to the form
\[
\{p;a_1,\ldots,a_{n-1},1\},
\]
and the admissibility conditions are given by (2.3) and (2.3').
When $d>1$, the remaining cases are treated by considering
extensions
\[
\Lambda=[\Lambda',v]
\]
subject to the divisibility condition
\[
a_n\mid\gcd(p,d),
\]
the vertex-inclusion condition, and the finite admissibility test
derived from (2.5). These results give a finite recursive procedure
in arbitrary dimension, provided that the classification in the
preceding dimension is known.

Second, in dimension~5, the Case~1 enumeration yields exactly
$83$ equivalence classes for the free problem. Among them, $78$
coincide with the cases reported by Bantegnie, while the remaining
five arise from allowing zero coefficients in the Case~1
parametrization and correspond naturally to embeddings of
lower-dimensional solutions.

Using the complete classification of four-dimensional free
admissible lattices, we also verify all remaining cases. After global
classification under the signed permutation symmetries of the
five-dimensional crosspolytope, these remaining cases give $48$
equivalence classes, of which $46$ are equivalent to classes already
represented in Case~1. Consequently, there are exactly
\[
83+(48-46)=85
\]
equivalence classes of five-dimensional free admissible lattices.
Exactly two of these classes do not admit a Case~1 representation.

For the ordinary problem in dimension~5, we have restricted our
computational conclusions to Case~1. The Case~1 enumeration yields
572 representatives of equivalence classes. Moreover, our computation shows that the
example reported by Bantegnie for $p=35$ is not admissible. This
provides a correction to the previously available Case~1 results
and illustrates the usefulness of the systematic verification
procedure developed in this paper.

Third, in dimension~6, we determined the exact existence thresholds
for Case~1. In the free case,
\[
p_6^*=194,
\]
while in the ordinary case,
\[
p_6=210.
\]
More precisely, Theorem~6.1 gives the complete sets of integer
values of $p$ for which no corresponding Case~1 admissible lattice
exists within the finite range required by Theorem~2.5, together
with the resulting exact thresholds. The complete Case~1
enumeration yields 108,986 representatives in the free case and
410,366 representatives in the ordinary case.

An interesting phenomenon observed in dimension~6 is that the
existence of Case~1 admissible lattices is not monotone in $p$.
For example, in the free case, admissible lattices exist for
\[
p=178,\qquad p=181,\qquad p=194,
\]
although no such lattices exist for several nearby values of $p$.
Thus, the existence problem cannot be described solely by a simple
monotone condition on the size of $p$. This suggests that the
arithmetic structure of $p$ may play an important role in the
existence of admissible lattices and deserves further theoretical
investigation.

The complete computational data used in dimensions 5 and 6, together with the MATLAB source code and the corresponding computational output, are publicly available on Zenodo \cite{wang2026data} in order to facilitate independent verification and further investigation.

Despite the progress obtained in low dimensions, the asymptotic
behavior of the parameters $p_n$ and $p_n^*$ remains largely open.
Blichfeldt's bound gives
\[
p_n<B(n)
\sim
n!
\left(\frac{2e}{3\pi}\right)^{n/2}
\frac{n}{\sqrt{2}},
\]
while Cusick and Wolfskill \cite{cusick1988} established the lower bound
\[
p_n^*\geq\frac{n!}{2^n}.
\]
These estimates leave a substantial gap in our understanding of the
asymptotic behavior of $p_n$ and $p_n^*$, and determining their true
orders of growth remains an important problem.

\begin{problem}
Determine the asymptotic orders of $p_n$ and $p_n^*$ as
$n\to\infty$. In particular, can the known upper bounds be
substantially improved, and can the gap between the known growth
estimates for $p_n$ and $p_n^*$ be reduced?
\end{problem}

A further direction is to develop a theoretical understanding of
the arithmetic phenomena observed in the low-dimensional
computations. In particular, it would be desirable to determine
which arithmetic properties of $p$ influence the existence of
Case~1 admissible lattices and whether the recursive structure
established in this paper can be combined with additional
arithmetic information to obtain stronger bounds in higher
dimensions. Such results could potentially reduce the
computational complexity of the classification problem and,
more importantly, lead to a deeper understanding of the
relationship between lattice geometry, admissibility, and the
arithmetic structure of the parameter $p$.

\section*{Acknowledgments}

\noindent
This work was supported by the National Natural Science Foundation of China
(Grant Nos.~12226006 and 12371350) and the National Key Research and
Development Program of China (Grant No.~2018YFA0704701).
The authors are grateful to Professor C.~Zong for his supervision and
helpful discussions. We also thank the anonymous reviewers for their
valuable comments and suggestions.

\subsection*{Conflict of Interest}
The authors declare that they have no conflict of interest.

\end{document}